\documentclass[11pt,a4paper,reqno]{amsart}
\usepackage[T1]{fontenc}
\usepackage{lmodern,amssymb,mathtools,mathrsfs}
\usepackage[expansion=false]{microtype}
\usepackage[textwidth=152mm,textheight=236mm,centering,headsep=6mm]{geometry}
\usepackage[hidelinks,bookmarksnumbered=true,
pdftitle={Linear bounds for generalized theta functions},
pdfauthor={Xucheng Zhang}]{hyperref}
\usepackage{enumitem}
\setlist[enumerate]{label=\textup{(\roman*)},leftmargin=2em,itemsep=3pt,topsep=5pt}
\newtheorem{theorem}{Theorem}[section]
\newtheorem{lemma}[theorem]{Lemma}
\newtheorem{proposition}[theorem]{Proposition}
\newtheorem{corollary}[theorem]{Corollary}
\numberwithin{equation}{section}
\DeclareMathOperator{\rk}{rk}
\DeclareMathOperator{\Hom}{Hom}
\DeclareMathOperator{\End}{End}
\DeclareMathOperator{\Pic}{Pic}
\DeclareMathOperator{\SU}{SU}
\DeclareMathOperator{\tr}{tr}
\DeclareMathOperator{\im}{im}
\newcommand{\LL}{\Lambda}
\newcommand{\OO}{\mathcal O}
\newcommand{\GG}{\mathscr G}
\newcommand{\MM}{\mathscr M}
\newcommand{\PP}{\mathbb P}
\newcommand{\eps}{\varepsilon}
\newcommand{\olK}{\overline K}
\newcommand{\gen}{\mathbb G_m}
\newcommand{\Hp}{H^{\dagger}}
\newcommand{\Gp}{G^{\dagger}}
\newcommand{\pp}{\operatorname{pp}}
\newcommand{\su}{\SU_C(r,L)}
\newcommand{\ud}{\mathrm{U}_C(r,d)}
\title[Generalized theta functions]{Linear bounds for generalized theta functions}
\author{Xucheng Zhang}
\address{(X.\ Zhang) Beihang University, School of Mathematical Sciences,
Beijing 102206, China}
\email{\href{mailto:xuchengz@buaa.edu.cn}{xuchengz@buaa.edu.cn}}
\date{\today}
\subjclass[2020]{14H60, 14D20, 16K20}
\keywords{Generalized theta divisor, semistable bundle, base point, division algebra}
\begin{document}
\begin{abstract}
We prove linear bounds for global generation of generalized theta line bundles on moduli spaces of semistable bundles of rank $r$ on a smooth projective curve. For every integer $m \geq 2$, the $m$-th tensor power is globally generated when $r \leq 2m+1$ on fixed-determinant moduli and when $r<2m$ on the full moduli space, in every degree. This proves the base point freeness assertions in two conjectures of Popa. 
\end{abstract}
\maketitle

\section{Introduction}

Let $k$ be an algebraically closed field,
and let $C$ be a smooth projective connected curve over $k$ of genus $g \geq 2$.
Denote by $\ud$ he moduli space of semistable vector
bundles of rank $r \geq 2$ and degree $d \in \mathbb{Z}$. For any $L \in \Pic^d(C)$, let
$\su$ be the fibre of the determinant morphism
$\det: \ud \to \Pic^d(C)$ over $L$, and let $\LL_L$ be the ample generator
of its Picard group \cite{DN89, Hof12}. 

Recall that an auxiliary bundle $F_0$ with
\[
 \rk F_0=\dfrac{r}{\gcd(r,d)} \text{ and }
 \deg F_0=\dfrac{r(g-1)-d}{\gcd(r,d)}
\]
defines, via determinant of cohomology, a line bundle on $\ud$ together with a section $\vartheta_{F_0}$. The restriction of this line bundle to $\su$ is nothing but the ample generator $\LL_L$. The section $\vartheta_{F_0}$ vanishes at $[E] \in \ud$ precisely when $H^0(C,E \otimes F_0) \neq 0$. If it does not vanish identically, we denote its divisor of zeros by $\Theta_{F_0}$.

Our main result is the following.

\begin{theorem}\label{th:main}
For every degree $d$ and every integer $m\geq2$ the following hold.
\begin{enumerate}
\item If $r\leq 2m+1$, then $\LL_L^{\otimes m}$ is globally generated
on $\su$ for every $L\in\Pic^d(C)$.
\item If $r<2m$, then $\OO_{\ud}(m\Theta_{F_0})$ is globally generated
on $\ud$ for every such theta divisor.
\end{enumerate}
\end{theorem}

Thus it suffices to take $m\geq\max\{2,\lfloor r/2\rfloor\}$ in (i)
and $m\geq\lfloor r/2\rfloor+1$ in (ii). In degree zero this gives, in
every characteristic, the two bounds proposed over $\mathbb C$ by Popa
\cite[Conjecture~5.5 and Conjecture/Question~5.6]{Pop01}.
See also the question after \cite[Theorem~8.1]{PR03} and the base point
freeness assertions in \cite[Conjecture~7.20]{Pop13}.

\begin{corollary}\label{th:popa}
For every smooth projective connected curve $C$ of genus at least $2$ over
an algebraically closed field $k$, the following assertions hold.
\begin{enumerate}
\item On $\SU_C(r,\OO_C)$, the line bundle $\LL_{\OO_C}^{\otimes m}$ is
globally generated for every $r\geq2$ and $m\geq r-1$.
\item On $\mathrm{U}_C(r,0)$, the line bundle $\OO(m\Theta_{N_0})$ is globally
generated for every $r\geq1$, $m\geq r+1$ and
$N_0\in\Pic^{g-1}(C)$.
\end{enumerate}
\end{corollary}
\begin{proof}
For $r\geq3$ both assertions follow from Theorem~\ref{th:main}, since
$m\geq r-1$ implies $r<2m$. In rank two the theorem applies for
$m\geq2$, and global generation of $\LL_{\OO_C}$ follows from
\cite[Proposition~1.6.2]{Ray82}, which holds in every characteristic.
In rank one the
second assertion is the classical global generation of $m\Theta$ on
the Jacobian for $m\geq2$.
\end{proof}
\subsection*{Previous work}
Faltings' criterion \cite{Fal93} characterizes semistability by the existence of an auxiliary bundle whose tensor product with the given bundle has no cohomology. Effective versions were obtained by Le Potier \cite{LP96}, Hein \cite{Hein97}, Popa \cite{Pop01,Pop02} and Popa--Roth \cite{PR03}. In characteristic $0$ and degree $0$, Popa--Roth prove the uniform bound $m\geq\lfloor r^2/4\rfloor$ on fixed-determinant moduli \cite[Theorem~8.1]{PR03}. Combined with Popa's theorem on Verlinde bundles \cite[Proposition~5.2 and the sufficient direction of Theorem~5.3]{Pop02}, this gives
$m\geq\max\{r+1,\lfloor r^2/4\rfloor\}$ on $\mathrm{U}_C(r,0)$,
and proves Corollary~\ref{th:popa} (ii) for $r\leq5$
\cite[Corollary~8.2]{PR03}. The assertion in \cite[Theorem~5.3]{Pop02} that global generation fails at $m=r$ was updated in \cite[Remark~7.13, footnote~13]{Pop13}. 
The sufficient direction remains
valid. See also Oprea's observation in \cite[Proposition~7.16]{Pop13}.

Biswas--Hein \cite{BH} treat the cohomological criterion over perfect
fields, and Hein--Ploog \cite{HP14} give effective tests with a prescribed
auxiliary determinant. Related estimates on stacky curves appear in
\cite{DHMT24}. The comparison with quiver moduli in
\cite[Remark~6.1.2]{BDFHMT26} recalls the quadratic bound for curves
and the conjectural linear dependence on rank. Examples of base points
for fixed $m$ and large rank are constructed in \cite{CGT,Pop99,Ray82}.
For point separation and very ampleness we refer to \cite{EP04}.
\subsection*{Idea of the proof}
A theta section defined by $F$ is
non-zero at $[E] \in \ud$ if and only if $H^\bullet(C,E\otimes F)=0$.
On $\su$, a bundle $F$ with the rank and degree of $F_0^{\oplus m}$
gives a section of $\LL_L^{\otimes m}$. On $\ud$ we also require
$\det F \simeq (\det F_0)^m$. The precise
cohomological statement is Proposition~\ref{th:aux}.

First, let $E$ be semistable of rank $r$ and degree $0$, and let $F$
be a generic stable bundle of rank
$m$ and degree $m(g-1)$. The fibre of the moduli stack of these auxiliary bundles over the generic point of its coarse moduli space is a $\mathbb G_m$-gerbe of index $m$ \cite{BDH,DL,Hof}. Assume $H^0(C,E\otimes F) \neq 0$.
Saturating the contraction images of the sections of $E\otimes F$ and
of $E^\vee\otimes F^\vee\otimes\omega_C$ gives subbundles
of $E$ and $E^\vee$ of ranks $a$ and $b$. Their natural pairing vanishes when
the auxiliary determinant varies, and also for prescribed determinant
if $r<m^2$. A principal part at $x$ in the tensor product of the first
subbundle with $F$ lifts to a section. Its value at $y$ modulo this
tensor product is independent of the lift. Comparing this value with
the infinitesimal change of evaluation at $y$ and applying an inequality
of Iwamasa \cite[Lemma~2.5]{Iwa} gives
\[
 m^2\leq a^2 \text{ or } m^2\leq a(a+1),
\]
according as the auxiliary determinant varies or is fixed.
Both imply $a\geq m$, and duality gives $b\geq m$. Since $a+b\leq r$,
this proves vanishing for $r<2m$. This range already suffices for
Corollary~\ref{th:popa}.

The division algebra estimate and the separate bounds on the rank and
number of summands of a linear map follow
\cite[\S3.4, Claims~3.9--3.10]{Iwa}. For earlier bounds for matrix
semi-invariants see \cite{DM17}. The geometric step here is the comparison
of principal parts with variation of evaluation. It is carried out in
Sections~\ref{sec:variation} and \ref{sec:strict}. For $r=2m$ or
$2m+1$, with auxiliary determinant varying, one of $a,b$ equals $m$.
Interchanging the Serre-dual problems if necessary, we may assume
$a=m$. In Section~\ref{sec:eq} we show that the scheme parametrizing
rank-one homomorphisms $E^\vee\to F$ up to scalar then has length $m$. A count with
multiplicities on the Jacobian excludes this for stable $E$.
The intersection calculation uses
the classical method for counting maximal subbundles
\cite{Hol04,LN03}, restricted here to line bundles admitting a map
from $E^\vee$. Finally, Section~\ref{sec:transfer} passes to arbitrary
degree using a finite separable cover and proves the theorem using
determinant of cohomology. Descent in positive characteristic follows
the argument of Hoffmann \cite[Theorem~3.7]{Hof12}.

\section{The generic auxiliary bundle}\label{sec:generic}

Until Section~\ref{sec:transfer} take $\deg E=0$, allow $r\geq1$,
and let $N=m(g-1)$, $m\geq2$. Let $\MM$ be either the stack of stable
bundles of rank $m$ and degree $N$ or its fibre over a point
$\Delta\in\Pic^N(C)$ under the determinant map to the Picard
scheme. In the second case we do not choose a trivialization of
the determinant. Both stacks are smooth and irreducible, with scalar
stabilizers, and are $\gen$-gerbes over their stable coarse moduli spaces $M$.
We use the usual results on these stacks and on density of the stable
locus \cite{Hof,Hof12}. Let $K=k(M)$ and
$\GG=\MM\times_M\operatorname{Spec}K$, and write $F$ for the
universal bundle on $C\times\GG$.
A geometric generic bundle is the pullback of $F$ to a point of
$\GG$ over $\olK$.

A bundle on $\GG$ has weight $j$ if the scalar $\lambda$ acts by
$\lambda^j$.
The index of $\GG$ is the smallest positive rank of a bundle of weight
one on $\GG$.
We recall the consequence of the generic index calculation that we need.

\begin{lemma}\label{lem:index}
For either choice of $\MM$, every vector bundle of scalar weight one
on $\GG$ is a direct sum of copies of a simple object $T$ of rank $m$.
For each $x\in C(k)$ one may take $T=F_x$. The algebra
$D=\End_{\GG}(T)$ is central division over $K$ with $\dim_K D=m^2$.
After choosing a point of $\GG$ over $\olK$, the natural map
$D\otimes_K\olK\to\End_{\olK}(T_{\olK})$ is an isomorphism.
\end{lemma}

\begin{proof}
Take $T=F_x$. Its endomorphism algebra descends to a central simple
$K$-algebra $D$ of degree $m$. The generic index is $m$ in every
characteristic. Indeed, tensoring by a line bundle of degree $1-g$
reduces to degree $0$, where the ranks of weight-one bundles are
precisely the multiples of $m$ by
\cite[Corollary~3.14 (i)]{Hof}.
For varying determinant apply the same result over the function field
of $\Pic^N(C)$ with its generic Poincar\'e line bundle, as in
\cite[Remark~1.4 (ii)]{Hof}.
Thus $D$ is division. See also \cite{BDH,DL} for the index calculation
in characteristic $0$.

For a bundle $V$ of weight one, $\mathcal{H}om(T,V)$ has weight zero
and descends to a finite-dimensional right $D$-vector space. The evaluation map
\[
                  \Hom_{\GG}(T,V)\otimes_D T\to V
\]
is an isomorphism, as can be checked by matrix Morita equivalence after
splitting the gerbe. Thus $V$ is a direct sum of copies of $T$.
The last assertion follows from the same splitting.
\end{proof}

\begin{lemma}[Iwamasa {\cite[Lemma~2.5]{Iwa}}]\label{lem:rank}
Let $D$ be a central division algebra of dimension $m^2$ over $K$.
For a non-zero $K$-linear map
\[
 f:D \to D \text{ sending } p \mapsto \sum_{i=1}^{t} b_i p a_i \text{ for } a_i,b_i \in D
\]
one has $m^2\leq t\,\rk_K f$.
\end{lemma}

\begin{proof}
We recall Iwamasa's argument to track equality. Use a presentation with the
least number $t$ of terms. Each of the two lists of coefficients is
$K$-linearly independent. The map
\[
 D\otimes_K D^{\rm op}\to\End_K(D) \text{ sending }
 b\otimes a^{\rm op} \mapsto(p \mapsto bpa)
\]
is an isomorphism, as one sees on matrix units after scalar extension.
Consequently the columns $v(q)=(qa_i)_{i=1}^t$ for $q\in D$ span the
right $D$-vector space $D^t$. Indeed a row annihilating all these columns must
be zero by the displayed isomorphism and independence of the $a_i$.
Choose a basis $v(q_1),\ldots,v(q_t)$. Then
\begin{equation}\label{eq:basis}
 D\to(\im f)^t \text{ sending } p \mapsto(f(pq_j))_{j=1}^t
\end{equation}
is injective. If all entries vanish, the row $(b_i p)_i$ kills a basis,
so $p=0$. Taking dimensions proves the lemma.
\end{proof}

\section{Principal parts and evaluation}\label{sec:variation}

We will compare a principal part at $x$ with the variation of evaluation
at $y$. Fix a semistable $E$ of degree $0$ and set
\[
 H=H^0(C,E\otimes F) \text{ and }
 \Hp=H^0(C,E^\vee\otimes F^\vee\otimes\omega_C).
\]
Here cohomology denotes pushforward to $\GG$. It can be computed
after choosing a geometric point of the gerbe. The two bundles on the gerbe have
weights $1$ and $-1$ and equal ranks by Riemann--Roch and Serre duality.
Assume $H\ne0$. Let $G\subseteq E_K$ and $\Gp\subseteq E_K^\vee$ be the
saturations of the images of the contraction maps
$H\otimes F^\vee\to E$ and
$\Hp\otimes F\otimes\omega_C^{-1}\to E^\vee$.
Their images have weight $0$ and descend to $C_K$. Let $Q=E_K/G$
and $a=\rk G$, $b=\rk\Gp$. Both ranks are positive. All sections
of $E\otimes F$ lie in $G\otimes F$, by adjunction.

All points chosen below lie in $C(k)$, and we omit the finitely many
at which either contraction image differs from its saturation.
At each remaining point, contractions of section values span the
corresponding fibres. Any infinite set of these constant points is
dense in $C_{\olK}$.

\begin{lemma}\label{lem:base}
At a geometric generic bundle $F$, every section of $E\otimes F$
lifts over every first-order deformation in $\MM$. For each fixed
point $y$ as above, the contraction image in such a deformation is a
rank-$a$ direct summand of the constant bundle with fibre $E_y$.
\end{lemma}
\begin{proof}
Over a dense open in the smooth integral stack $\MM$, cohomology
of the universal tensor product commutes with arbitrary base change.
Indeed it is locally computed by a two-term complex of vector bundles
whose differential has constant rank after shrinking. One obtains such
a complex by twisting by a large effective divisor and restricting to
that divisor, as in \cite[\S4.1]{ABB22}. On this open the contraction at the fixed point
$y$ is a map of vector bundles. Its generic rank is $a$, so every
$(a+1)$-minor vanishes identically by reducedness. Some $a$-minor
is a unit locally after further shrinking. The image is therefore a
direct summand and its formation commutes with base change. Every
infinitesimal deformation of the geometric generic bundle factors
through these opens, since its source has a single underlying point.
The open may depend on $y$.
\end{proof}

Choose a local parameter $z$ at $x$. We identify
simple principal parts with fibre values using $1/z$, and $\omega_{C,x}$
with the ground field using $dz$. For a section $v$ with at most a
simple pole at $x$, write $\pp_x(v)$ for the fibre value of $zv$ at $x$.
In calculations with sections we now
work over $\olK$. Allow $p\in\End(F_x)$ arbitrary when the determinant
varies, and require $\tr(p)=0$ when it is fixed. Choose a neighbourhood $U$
of $x$ on $C_{\olK}$ with a frame of $F$, on which $z$ is regular
with only one zero. Let $U'=C_{\olK}\setminus\{x\}$. Glue the
constant deformations on $U$ and $U'$ by the automorphism
\[
                  1+\eps p/z \text{ with } \eps^2=0,
\]
of $F$ over $U\cap U'$, from the $U$ copy to the $U'$ copy.
Here $p$ is extended as a constant matrix in the chosen frame.
The determinant changes by $1+\eps\tr(p)/z$, so these deformations
belong to $\MM$.
If $s\in H$ lifts, the coefficient of $\eps$ on $U'$
is a section $v\in H^0(C,(E\otimes F)(x))$ satisfying
\begin{equation}\label{eq:pp}
              \pp_x(v)=(1\otimes p)s(x).
\end{equation}
Indeed, the coefficient on $U$ is regular at $x$ and the change of
frame adds precisely the displayed polar term.

The residue calculation below is the local form of the usual tangent
space calculation for cohomological loci
\cite[Proposition~3.6]{HHN21}. For prescribed determinant, we also use
the generic index to exclude a nonzero scalar.

\begin{lemma}[Orthogonality]\label{lem:orth}
If the auxiliary determinant varies, or if it is fixed and $r<m^2$,
then $\Gp$ annihilates $G$. In particular $a+b\leq r$.
For every $x$ as above, all principal parts in $G_x\otimes F_x$ lift
to sections of $(E\otimes F)(x)$.
\end{lemma}
\begin{proof}
For $s\in H$ and $t\in\Hp$ write
$s_x:F_x^\vee\to E_x$ and $t_x:E_x\to F_x^\vee$ for evaluation,
using $dz$ for the second map. The residue pairing of \eqref{eq:pp}
with $t$ gives
\[
                      \tr(t_xs_x p^\vee)=0
\]
for every allowed $p$. Here $p^\vee$ is the transpose endomorphism.
For arbitrary $p$ this gives $t_xs_x=0$. For traceless $p$ it gives
$t_xs_x=\lambda_x(s,t) \cdot 1_{F_x^\vee}$.

In the latter case the bilinear composition factors through the scalar
line subbundle $\OO_{\GG} \cdot 1_{F_x^\vee} \subseteq \End(F_x^\vee)$.
This factorization descends from a splitting field, and the map
$\OO_{\GG}\to\OO_{\GG} \cdot 1_{F_x^\vee}$ is an isomorphism.
The resulting scalar pairing defines a morphism
$\lambda_x:H\to(\Hp)^\vee$ between bundles of weight one. The composite
\[
 H\otimes F_x^\vee\to E_x
     \to (\Hp)^\vee\otimes F_x^\vee
\]
is $\lambda_x\otimes1$, the second arrow being dual evaluation.
By Lemma~\ref{lem:index} a nonzero $\lambda_x$ has rank at least $m$,
since its image has weight one. Its tensor product with the identity
would have rank at least $m^2$, yet it factors through $E_x$.
Hence $\lambda_x=0$.

Thus $t_xs_x=0$ in both cases. Contractions span the indicated fibres,
giving orthogonality at the chosen points and hence everywhere.
The boundary map from simple principal parts of $E\otimes F$ at $x$
to $H^1(C,E\otimes F)$ is dual to evaluation of $\Hp$ under the
residue pairing. It kills $G_x\otimes F_x$, which proves the lifting
assertion even when only trace-zero deformations were used.
\end{proof}

Under the hypotheses of Lemma~\ref{lem:orth}, take distinct points
$x,y$ as above and define
\begin{equation}\label{eq:L}
 L_{x,y}:G_x\otimes F_x\to Q_y\otimes F_y \text{ sending }
 w\to v(y)\bmod G_y\otimes F_y,
\end{equation}
where $\pp_x(v)=w$. Differences of lifts lie in $H$, so the map is
well defined. It is a morphism between weight-one bundles on $\GG$.
Indeed take the inverse image of $G_x\otimes F_x$ in
$H^0(C,(E\otimes F)(x))$ and divide by the kernel $H$. The resulting
isomorphism with $G_x\otimes F_x$ can be checked after splitting.
Evaluation at $y$ modulo $G_y$ factors through this quotient. Thus
no choice of a splitting or of lifts enters the definition.

\begin{lemma}\label{lem:delta}
After splitting, for each allowed $p$ there is a linear map
$\delta_p:G_y\to Q_y$ with
\begin{equation}\label{eq:var}
 L_{x,y}\big((1\otimes p)s(x)\big)=(\delta_p\otimes 1)s(y)
                         \text{ for all }s\in H .
\end{equation}
\end{lemma}
\begin{proof}
Trivialize the deformation of $F$ at $y$ by the identification over $U'$.
By Lemma~\ref{lem:base} the contraction image at $y$ deforms as a
direct summand of $E_y$ over the dual numbers. Its tangent is the
map $\delta_p$ which sends $u\in G_y$ to the class of $u'$ in $Q_y$
for any lift $u+\eps u'$ in that summand. This class is well defined
because the summand is flat and split. Evaluate a lifted section at
$y$. All contractions of $s(y)+\eps v(y)$ with $F_y^\vee$ belong to
this same summand. Taking their classes to first order gives
\eqref{eq:var} by \eqref{eq:pp} and \eqref{eq:L}.
\end{proof}

\begin{lemma}\label{lem:nonzero}
For all but finitely many $x$, the map $L_{x,y}$ is non-zero
for all but finitely many $y\ne x$.
\end{lemma}
\begin{proof}
We have $H^0(C,G\otimes F)=H\ne0$, whereas
$\chi(G\otimes F)=m\deg G\leq0$ by semistability, which persists
under field extension. Hence $H^1(C,G\otimes F)\ne0$.
Choose a nonzero Serre-dual section after splitting. At every
$x$ outside its finite zero set, some principal part in $G_x\otimes F_x$
pairs nontrivially with it. This part cannot lift in $(G\otimes F)(x)$.
By Lemma~\ref{lem:orth} it lifts in $(E\otimes F)(x)$, so its lift has
nonzero image in $(Q\otimes F)(x)$, since $G$ is saturated. The image
is non-zero at all but finitely many $y$, as required.
\end{proof}

\section{The strict inequality}\label{sec:strict}

The preceding comparison gives a lower bound on both contraction ranks.

\begin{proposition}\label{prop:strict}
Assume $H\ne0$. For varying auxiliary determinant one has $a,b\geq m$.
The same conclusion holds for fixed auxiliary determinant if $r<m^2$.
\end{proposition}
\begin{proof}
Choose $x,y$ with $L_{x,y}\ne0$ and a nonzero row of this
map in a $K$-basis of $Q_y$. Identify $F_x,F_y$ with $T$ by
Lemma~\ref{lem:index}. In $K$-bases of $G_x,G_y$ write the chosen
row as $(l_1,\ldots,l_a)$ with $l_i\in D$. For a morphism
$\sigma:T\to H$ let $s_i(x),s_i(y)\in D$ denote the coordinates
of its evaluations in these bases. Form the $K$-linear map
\begin{equation}\label{eq:f}
 f_\sigma:D\to D \text{ sending }
                 p \mapsto \sum_{i=1}^{a} l_i p\,s_i(x).
\end{equation}
Following \cite[\S3.4]{Iwa}, we bound the rank of $f_\sigma$
separately from the number of summands in \eqref{eq:f}.
After splitting the gerbe, \eqref{eq:var}
holds for every vector
in the image of $\sigma$. Thus for allowed $p$, the matrix
$f_\sigma(p)$ belongs to the span of the $a$ matrices $s_i(y)$ over $\olK$.
The coefficients come from one row of $\delta_p$, common to all these
vectors. Since $D$ becomes the full matrix algebra and rank is preserved
by scalar extension, this proves
\begin{equation}\label{eq:upper}
 \rk_K f_\sigma\leq
 \begin{cases}
 a&\text{for varying determinant},\\
 a+1&\text{for prescribed determinant}.
 \end{cases}
\end{equation}
In the second line the trace-zero subspace has codimension one. This
argument requires no descent statement about the chosen deformations.

For some $\sigma$ the map \eqref{eq:f} is nonzero. Otherwise
$\sum_i l_i\otimes s_i(x)^{\rm op}=0$ for every $\sigma$ by the
isomorphism in Lemma~\ref{lem:rank}. A $K$-linear functional on $D$
nonzero on some $l_i$ yields a common nontrivial relation on
the evaluation coordinates at $x$. The images of all $\sigma$ span $H$,
so this contradicts the spanning property of the contractions at $x$.

Applying Lemma~\ref{lem:rank} and \eqref{eq:upper} gives
$m^2\leq a^2$ or $m^2\leq a(a+1)$, respectively. Either implies
$a\geq m$. The isomorphism $F\mapsto\omega_C\otimes F^\vee$ of
the corresponding moduli stacks exchanges the problems for $E$
and $E^\vee$ and sends $\Delta$ to $\omega_C^m\otimes\Delta^{-1}$
when prescribed. Applying the same argument gives $b\geq m$.
\end{proof}

\begin{corollary}\label{cor:strict}
For $r<2m$ and $m\geq2$, a semistable bundle $E$ of degree zero and
rank $r$ satisfies $H^\bullet(C,E\otimes F)=0$ for a general stable
bundle of rank $m$ and degree $N$, also with any prescribed determinant
of degree $N$.
\end{corollary}
\begin{proof}
We have $r<2m\leq m^2$. If $H\ne0$, then
$2m\leq a+b\leq r$ by Proposition~\ref{prop:strict} and
Lemma~\ref{lem:orth}. This contradiction gives vanishing at the generic
point. Apply semicontinuity and the equality of the two cohomology
dimensions.
\end{proof}

\section{The equality case}\label{sec:eq}

The strict inequality is enough for Corollary~\ref{th:popa}.
To obtain Theorem~\ref{th:main} (i) in ranks $2m$ and $2m+1$, we now
let the auxiliary determinant vary and examine equality in
Lemma~\ref{lem:rank}. We will compare the length of a finite scheme
with an intersection number on the Jacobian.

\begin{lemma}\label{lem:field}
Suppose $f(p)=\sum_{i=1}^{m}b_i p a_i$ has rank $m$ in
Lemma~\ref{lem:rank}. Let $S=\operatorname{span}_K\{a_i\}$,
$V=\im f$, and for any non-zero subspace $U\subseteq D$ put
$R(U)=\{c\in D:Uc\subseteq U\}$. Then
\[
 \dim_K R(V)=m, a_1^{-1}S=C_D(R(V)), R(S)=C_D(R(V)),
\]
where $C_D$ denotes the centralizer.
\end{lemma}
\begin{proof}
By Lemma~\ref{lem:rank}, no expression for $f$ of this form has fewer
than $m$ summands. Thus both lists of coefficients are
$K$-linearly independent. Each $R(U)$ is a division subalgebra, since
a nonzero element in it maps $U$ bijectively to itself on the right.
With the columns of the proof of Lemma~\ref{lem:rank} write
\[
                     v(q)=\sum_j v(q_j)c_j(q).
\]
Now \eqref{eq:basis} is an isomorphism by equality of dimensions.
Since $f(pq)=\sum_j f(pq_j)c_j(q)$, surjectivity implies
$c_j(q)\in R(V)$ for each $q,j$. The $K$-linear injection
$q\mapsto(c_j(q))_j$ gives $\dim_K R(V)\geq m$.
Multiplication on the left by a nonzero element of $V$ embeds $R(V)$
into $V$, so equality holds. In particular the injection is onto.

It follows that for each $c\in R(V)$ the column $v(1)c$ equals some
$v(q)$, since its coefficients are in $R(V)$. Thus $a_i c=q a_i$
for every $i$, and $a_1^{-1}a_i$ commutes with $c$. The centralizer
of $R(V)$ has dimension $m^2/m=m$ by the centralizer theorem
\cite[Tag~074T]{stacks}. This proves $a_1^{-1}S=C_D(R(V))$.
The right stabilizer of a unital subalgebra is that subalgebra, and
left multiplication of $S$ by a unit preserves its right stabilizer.
\end{proof}

\begin{proposition}\label{prop:one}
Assume $H\ne0$, $\rk G=m$ and the auxiliary determinant varies.
Let $Z\subset\PP(H_{\olK})$ be the closed subscheme defined by
$\wedge^2s=0$, where $s:E^\vee\to F$ represents a point of
$\PP(H_{\olK})$. More precisely, expand $\wedge^2s$ in a basis
of $\Hom(\wedge^2E^\vee,\wedge^2F)$ over $\olK$.
Its coefficients are homogeneous quadratic equations defining $Z$.
Then $Z$ is finite of length $m$.
\end{proposition}
\begin{proof}
Omit also the finitely many exceptional choices of $x$ in
Lemma~\ref{lem:nonzero}, and choose all points in this proof from the
remaining set. Fix a pair with $L_{x,y}\ne0$ and choose
a nonzero row as in \eqref{eq:f}. For some $\sigma$ one has
$f_\sigma\ne0$. Whenever this holds, Lemma~\ref{lem:rank} and
\eqref{eq:upper} give $\rk_K f_\sigma=m$ and show that
\eqref{eq:f} uses the least possible number of summands.
Thus the $l_i$ are independent, and so are the $s_i(x)$.
The image equals the span of the $s_i(y)$, which are also independent.
Indeed the inclusion proved over $\olK$ descends as an inclusion of
$K$-spaces. Independence of the $l_i$ implies, for this fixed row and
every $\sigma$, that $f_\sigma=0$ forces $s_i(x)=0$ for all $i$.

Choose finitely many points $x$ such that the only morphism
$\sigma:T\to H$ vanishing at all of them is zero.
This is possible by finite dimensionality, since
a section vanishing at every such point is zero. Choose $y$ with
$L_{x,y}\ne0$ for all the chosen points. For each nonzero $\sigma$
one of these $x$ has nonzero evaluation on $\sigma$, so the $s_i(y)$
are independent. Thus $\sigma\mapsto s_1(y)$ embeds $\Hom_{\GG}(T,H)$
into $D$. Lemma~\ref{lem:index} now gives $H\simeq T$.

Fix an isomorphism $\sigma:T\to H$ and write
$S_x=\operatorname{span}_K\{s_i(x)\}$, $R_x=R(S_x)$.
Changing the identification $F_x\simeq T$ multiplies $S_x$ on the left
by a unit and hence preserves $R_x$. For every pair with $L_{x,y}\ne0$,
the chosen $\sigma$ has nonzero evaluation at $x$, since the
contractions span $G_x$. By Lemma~\ref{lem:field},
\[
                  R_x=C_D(R_y) \text{ and } S_x=s_1(x)R_x.
\]
Any two of the remaining points admit a common $y$ for which both maps
are nonzero.
Hence the $R_x$ all coincide with a single $R$, and $R=C_D(R)$.
It follows that $R$ is a commutative field of degree $m$ over $K$.

The field $R$ need not be separable over $K$. Nevertheless
$T_{\olK}$ is free of rank one over $R_{\olK}=R\otimes_K\olK$.
Indeed $D$ is free of rank $m$ as a left $R$-vector space, and the columns
of $D_{\olK}\simeq\End_{\olK}(T_{\olK})$ give
\[
             T_{\olK}^{\oplus m}\simeq R_{\olK}^{\oplus m}
\]
as $R_{\olK}$-modules. Thus $T_{\olK}$ is a projective module of rank one
on each local Artinian factor.

Choose any nonzero $K$-linear functional $R\to K$. Its multiplication
pairing is perfect, since $R$ is a field. After base change this
identifies $R_{\olK}$ with its dual, compatibly with its action.
The scheme of $R_{\olK}$-stable lines in $T_{\olK}$ therefore identifies
with $\operatorname{Spec}R_{\olK}$. To check this over an arbitrary
test scheme, dualize a stable line to a rank-one quotient of
$R_{\olK}$. The image of $1$ generates the quotient, and the action
on it defines an algebra homomorphism $R_{\olK}\to\OO$.
These constructions are inverse.

Using $\sigma$ to identify $\PP(H_{\olK})$ with $\PP(T_{\olK})$,
let $v$ be a local generator of the tautological line.
At every $x$ outside the exceptional set, evaluation factors through
the split surjection $E_x^\vee\to G_x^\vee$, and the resulting columns
are $s_i(x)v$. Since $S_x=s_1(x)R$ and $s_1(x)$ is invertible, their
$2\times2$ minors vanish exactly when the tautological line generated
by $v$ is $R_{\olK}$-stable. This equivalence holds over every test
scheme, because $1\in R$ and the tautological line is a direct summand.
Consequently the equations at one such point cut out
$\operatorname{Spec}R_{\olK}$. On this finite scheme the minors vanish
at every point outside the exceptional set, hence on the whole curve.
Indeed, expansion
in a basis of its coordinate ring reduces this to vanishing of a
section at infinitely many points on an integral curve.
Thus $Z\simeq\operatorname{Spec}R_{\olK}$ and
$\operatorname{length}Z=\dim_K R=m$.
\end{proof}

We next give a lower bound for this length when $E$ is stable, using
the determinantal method of
Lange--Newstead \cite[Theorem~3.1]{LN03}. Related counts of maximal line
subbundles and rank-one Quot intersection numbers appear in
\cite{Hol04,OT02,Oxb00} and \cite[Theorem~2.5]{Gillam}.
Here we restrict the line bundles to a locus determined by $E$.
Counting scheme lengths allows the argument to work in every
characteristic.

\begin{proposition}\label{prop:count}
Let $E$ be stable of degree zero and rank at least two, and let $F$ be
a geometric generic stable bundle of rank $m\geq2$ and degree
$N=m(g-1)$, with determinant varying. Let
$Z\subseteq\PP H^0(C,E\otimes F)$ be defined as in
Proposition~\ref{prop:one}. If $Z$ is finite and non-empty, then
\[
                    \operatorname{length}Z\geq m^{m+1}.
\]
\end{proposition}
\begin{proof}
Suppose $Z$ is finite and non-empty. Let $d_0$ be the largest degree
among the saturations in $F$ of the images of homomorphisms represented
by points of $Z$.
Each image before saturation is a line bundle quotient of
$E^\vee$, so stability gives $d_0\geq1$. Choose a reduced irreducible
component $W$ of
\[
             \{B\in\Pic^{d_0}(C):H^0(C,E\otimes B)\ne0\}
\]
whose base change contains one such saturated image of degree $d_0$.
Write $w=\dim W$. For the geometric generic $F$, consider pairs
$(B,[j])$ with $B\in W$ and $0\ne j:B\to F$ up to scalar.
Every $j$ has saturated image. Otherwise composing with a nonzero map
$E^\vee\to B$ gives a rank-one map with saturated image of degree
greater than $d_0$. Distinct pairs give distinct saturated lines in $F$,
each arising from a rank-one map. Thus the set of pairs is finite
and nonempty.

To compute the dimension of this incidence, we now let $F$ vary.
Over $W$ use a Poincar\'e line bundle, normalized at a fixed point of
$C(k)$, to represent $B$.
The stack of extensions
\[
 0\to B\xrightarrow{j} F\to A\to 0
\]
with $A$ locally free is smooth over
$W\times\operatorname{Bun}_{m-1,N-d_0}(C)$ by
\cite[Proposition~A.3 (ii)]{Hof10}, of relative dimension
\[
 \dim\operatorname{Ext}^1(A,B)-\dim\operatorname{Hom}(A,B)
 =-\chi(A^\vee\otimes B)=(2m-1)(g-1)-m d_0.
\]
Restrict to stable middle terms and quotient by scalars on $B$.
The resulting stack $\mathcal I$ parametrizes triples $(F,B,[j])$
with $j:B\hookrightarrow F$ a subbundle inclusion.
It is smooth over $W$.
By \cite[Proposition~A.3 (i)]{Hof10} its pure dimension is
\[
 w+(m-1)^2(g-1)+(2m-1)(g-1)-m d_0-1
 =m^2(g-1)+w-m d_0-1.
\]
Its map to the stack of stable $F$ is representable and of finite
type, since the fibres in families are the loci of subbundles in the
relative Quot scheme whose kernel is a line bundle with class in $W$.
The target has dimension
$m^2(g-1)$. The geometric generic fibre is finite and nonempty,
so a dominating component gives $w=m d_0+1$. The inverse image of
$W_{\mathrm{sing}}$ has strictly smaller dimension by smoothness over
$W$ and does not dominate. Thus the fibre $\mathcal I_F$ is supported
over $W_{\rm reg}$. It is also the scheme of all pairs
$(B,[j])$, since every geometric point represents an injection with
saturated image. The projective
bundle construction below shows that $\mathcal I_F$ is proper, hence
finite.

There is a closed immersion $\mathcal I_F\to Z$. To construct it, note
first that $h^0(C,E\otimes B)=1$ at every point in its support.
Otherwise, composition with a fixed injection $B\to F$ would give
a positive-dimensional projective space of points of $Z$.
On a neighbourhood of these points in the reduced scheme $W$,
cohomology and base change therefore give a line bundle of maps
$E^\vee\to B$. Composition with the universal injection defines
$\mathcal I_F\to\PP H^0(C,E\otimes F)$ and factors through $Z$.
The map is injective on geometric points, because the saturated image
line determines the pair $(B,[j])$.

It is also injective on tangent spaces. A tangent vector at $(B,[j])$
gives a map $\beta:B\to F/B$, using the usual tangent description of
the Quot scheme \cite[Proposition~2.2.7]{HL10}. If the projective class of the
composite is constant, then $\beta$ vanishes after precomposition with
the nonzero map $E^\vee\to B$. This map is generically surjective,
so $\beta=0$. The incidence is the fibre product of the locus of line
subbundles in the Quot scheme with $W\subseteq\Pic^{d_0}(C)$.
This holds in families, including over nonreduced bases. Indeed a
family of line subbundles is the pullback of the normalized Poincar\'e
bundle tensored with a line bundle from the base, which is exactly
the scalar ambiguity in $j$. Thus its tangent vector
is zero. It follows that $\mathcal I_F\to Z$ is finite,
unramified and universally injective. It is a closed immersion by
\cite[Tag~04XV]{stacks}. In particular,
\[
              \operatorname{length}\mathcal I_F
                 \leq\operatorname{length}Z.
\]

All intersections below are computed over $\olK$.
On $J=\Pic^{d_0}(C)$ let $\mathcal P$ be the
normalized Poincar\'e bundle
on $C\times J$, and let $\pi:C\times J\to J$ be projection.
Represent $R\pi_*(F\otimes\mathcal P^{-1})$ by a two-term complex
$V\to U$ in degrees zero and one, using a sufficiently large effective
divisor on $C$. Then $\rk U-\rk V=m d_0$. On the projective bundle
of lines $p:\PP(V|_W)\to W$ the pairs form the zero scheme of the
section of $\OO(1)\otimes p^*U$ induced by $V\to U$. This follows
in families by restricting the differential to the tautological line.
The zero scheme is supported in the smooth locus of the ambient space
and has expected dimension zero, since
$\dim\PP(V|_W)=w+\rk V-1=\rk U$.
The section is therefore regular along its zero scheme, including
when that scheme is nonreduced.
The top Chern class and projective bundle formulae
\cite[\S\S 3.1--3.2 and Proposition~14.1]{Fulton} give
\[
 \operatorname{length}\mathcal I_F
   =\int_{\PP(V|_W)}c_{\rk U}(\OO(1)\otimes p^*U)
   =\int_W c_w(U-V).
\]

Choose a line bundle $B_0$ of degree $d_0+g-1$ and let
\[
       \theta=c_1\bigl(-R\pi_*(B_0\otimes\mathcal P^{-1})\bigr).
\]
The corresponding determinant section has divisor supported on the
classical theta divisor, transported by $B\mapsto B_0\otimes B^{-1}$.
This support is irreducible and ample in every characteristic
\cite[\S6]{MilJac}, so $\theta$ is ample.
Use rational $\ell$-adic cohomology for a prime $\ell$ invertible in $k$
and write $c_1(\mathcal P)=d_0[\mathrm{pt}]+\gamma$, where
$\gamma\in H^1(C)\otimes H^1(J)$.
Grothendieck--Riemann--Roch \cite[Theorem~15.2]{Fulton}, first for
$B_0$ and then for $F$, gives
\[
 \operatorname{ch}\bigl(-R\pi_*(B_0\otimes\mathcal P^{-1})\bigr)
       =-\pi_*(\gamma^2)/2=\theta \text{ and }
 \operatorname{ch}(U-V)=m d_0+m\theta.
\]
Higher terms vanish by the cohomological degree on $C$.
Thus $c(U-V)=\exp(m\theta)$ and
\[
 \operatorname{length}\mathcal I_F
       =m^w\int_W\frac{\theta^w}{w!}.
\]
The integral is a positive integer. Positivity follows from ampleness.
For integrality, the same calculation shows that $\theta^w/w!$ is the cohomology
class of the integral Chern class
$c_w(-R\pi_*(B_0\otimes\mathcal P^{-1}))$.
Its intersection with $[W]$ therefore has integral degree.
Since $w=m d_0+1\geq m+1$, we obtain
\[
 \operatorname{length}Z\geq\operatorname{length}\mathcal I_F
                      \geq m^w\geq m^{m+1},
\]
as required.
\end{proof}

\begin{corollary}\label{cor:zero}
Let $E$ be a semistable bundle of degree zero and rank $r\leq2m+1$,
where $m\geq2$. Then $H^\bullet(C,E\otimes F)=0$ for a general stable
bundle $F$ of rank $m$ and degree $m(g-1)$.
\end{corollary}
\begin{proof}
For stable $E$ it remains to consider $r=2m$ and $2m+1$
with variable auxiliary determinant. If $H\ne0$, then
$a,b\geq m$ and $a+b\leq r$ by Proposition~\ref{prop:strict}
and Lemma~\ref{lem:orth}. Interchanging the Serre-dual problems if
necessary gives $a=m$. Propositions~\ref{prop:one} and
\ref{prop:count} contradict each other. The other ranks are covered
by Corollary~\ref{cor:strict}.

For semistable $E$, take its stable Jordan--H\"older factors. Each has
degree zero and rank at most $r$. The corresponding nonempty opens
for $F$ meet by irreducibility, and the cohomology sequences of the
extensions give the assertion.
\end{proof}

\section{Proof of the theorem}\label{sec:transfer}

We first pass to arbitrary degree. The following formulation also
allows one auxiliary bundle to be chosen for finitely many bundles.

\begin{proposition}\label{th:aux}
Let $E_1,\ldots,E_s$, $s\geq1$, be semistable bundles of rank $r\geq1$
and degree $d$. Write $d/r=c/q$ in lowest terms, with $q>0$, and let
$m\geq2$.
\begin{enumerate}
\item If $r\leq2m+1$, a general stable bundle $F$ of rank $mq$ and
degree $m(q(g-1)-c)$ satisfies
\begin{equation}\label{eq:van}
 H^0(C,E_i\otimes F)=H^1(C,E_i\otimes F)=0 \text{ for } 1\leq i\leq s.
\end{equation}
\item If $r<2m$, then for each
$\Delta\in\Pic^{m(q(g-1)-c)}(C)$, a general stable bundle $F$ of
rank $mq$ and determinant $\Delta$ satisfies \eqref{eq:van}.
\end{enumerate}
\end{proposition}

In (ii), the nonempty open subset may depend on both the $E_i$
and $\Delta$.

\begin{proof}
In degree zero the assertion follows by intersecting the nonempty opens
provided by Corollaries~\ref{cor:strict} and \ref{cor:zero}.
For arbitrary degree choose a finite separable morphism
$f:C'\to C$ of degree $q$ between smooth projective connected curves,
using the identity if $q=1$. Such a cover exists in every
characteristic. For $q>1$, choose $t\in k(C)$ of valuation one at a
point and normalize $C$ in the extension defined by
$X^q+tX+t$. This polynomial is Eisenstein at that point and has
nonzero derivative, so the extension is separable of degree $q$.
Write $g'$ for the genus of $C'$, which is at least two by
Riemann--Hurwitz.

Choose $A\in\Pic^c(C')$. The bundles
$E'_i=f^*E_i\otimes A^{-1}$ are semistable of degree zero.
Indeed pullback along a finite separable morphism preserves
semistability. If $f^*E_i$ were unstable, it would remain unstable
after pullback to the smooth curve corresponding to a Galois closure
of $k(C')/k(C)$. The generic fibre of the first destabilizing subbundle
is Galois invariant by uniqueness and descends to a $k(C)$-subspace
of the generic fibre of $E_i$. Saturate this subspace in $E_i$.
Its pullback is saturated and has the same generic fibre as the
destabilizing subbundle, so the two coincide. Their slopes then
contradict semistability of $E_i$. Twisting by a line bundle also
preserves semistability.

Put $B_f=\det f_*\OO_{C'}$. The norm $\mathrm{Nm}_f$ is surjective in
every degree, as one sees by lifting divisors point by point.
Riemann--Roch gives
\[
                   \deg B_f=1-g'+q(g-1).
\]

In the prescribed case choose $\Delta'\in\Pic^{m(g'-1)}(C')$ with
\[
 \mathrm{Nm}_f(\Delta')=
        \Delta\otimes \mathrm{Nm}_f(A)^m\otimes B_f^{-m}.
\]
The required norm has degree
$m(q(g-1)-c)+mc-m\deg B_f=m(g'-1)$, so such a line bundle exists.
By the degree-zero assertion
on $C'$ there is a stable $V$ of rank $m$ and degree $m(g'-1)$
such that $H^\bullet(C',E'_i\otimes V)=0$ for every $i$,
with determinant $\Delta'$ when required.
Set $F=f_*(V\otimes A^{-1})$. It has rank $mq$ and degree
$m(q(g-1)-c)$,
and by the projection formula
\[
 H^\bullet(C,E_i\otimes F)=H^\bullet(C',E'_i\otimes V)=0 .
\]
The determinant identity
$\det f_*W=\mathrm{Nm}_f(\det W)\otimes B_f^{\rk W}$
gives $\det F=\Delta$ when prescribed. The identity follows from the
definition of the norm on line bundles and a filtration of $W$ by
line bundle quotients.

The bundle $F$ is semistable. A subbundle of slope greater than
$\mu(F)$ would have positive Euler characteristic after tensoring by
$E_1$, contradicting vanishing. Finally the common vanishing condition
is open in the semistable stack and the stable locus is dense, with or
without a prescribed determinant \cite{Hof,Hof12}. This gives a
general stable choice.
\end{proof}

We finish by passing from cohomology vanishing to theta sections, using
descent in the form of \cite[proof of Theorem~3.7]{Hof12}.
For the ranks and degrees in Proposition~\ref{th:aux},
Riemann--Roch gives $\chi(E\otimes F)=0$. Determinant of cohomology
\cite{KM76} gives a line bundle on the semistable stack whose fibre at
$E$ is
\[
 \bigl(\det H^0(C,E\otimes F)\bigr)^\vee
       \otimes\det H^1(C,E\otimes F).
\]
It has a canonical section $\vartheta_F$, nonzero at $E$ exactly
when $H^\bullet(C,E\otimes F)=0$.
The line bundle depends only on the rank and determinant of $F$,
because these determine $[F]\in K_0(C)$ and determinant of cohomology
is multiplicative. See also \cite[Proposition~4.5(i)]{ABB22}.

Let $\pi$ be the adequate moduli space from the semistable stack to
$\ud$, and let $\mathcal A$ be the line bundle just constructed
from $F_0$. We recall why $\mathcal A$ descends in every characteristic.
For every integer $n\geq2$ with $r<2n$, Proposition~\ref{th:aux} (ii)
provides sections $\vartheta_F$ of $\mathcal A^n$, with
$\rk F=n\rk F_0$ and $\det F\simeq(\det F_0)^n$,
whose nonvanishing loci cover the stack.
Each such locus is a union of fibres of $\pi$. Indeed the stable
Jordan--H\"older factors all have Euler characteristic zero after
tensoring by $F$, so the cohomology sequence shows that
$H^\bullet(C,E\otimes F)=0$ is invariant under S-equivalence.
The good quotient property makes
this locus the inverse image of an open subscheme of $\ud$.
On these inverse images $\vartheta_F$ trivializes $\mathcal A^n$.
The transition functions descend by $\pi_*\OO=\OO$, so
$\mathcal A^n$ descends. Applying this to two consecutive values of
$n$ gives descent of $\mathcal A$ itself. The projection formula
then gives descent of every section of its powers.

On the stack with a chosen isomorphism $\det E\simeq L$, the line
bundle defined by $F$ is the $(-\rk F)$-th tensor power of the
determinant of cohomology line of $E$. For $\rk F=mq$, its descent
to $\su$ is therefore $\LL_L^{\,m}$ by
\cite[Theorem~3.7]{Hof12}, independently of $\det F$.
This extends the calculation of Dr\'ezet--Narasimhan \cite{DN89}.
On $\ud$ the descended line defined by $F_0$ is
$\OO(\Theta_{F_0})$ when the zero scheme of the canonical section is
a divisor.
Comparison with $F_0^{\oplus m}$ identifies the line of
$\vartheta_F$ with $\OO(m\Theta_{F_0})$ if
$\det F\simeq(\det F_0)^m$.

\begin{proof}[Proof of Theorem~\ref{th:main}]
For each point $[E]\in\su$, Proposition~\ref{th:aux} (i) gives an
auxiliary bundle $F$ such that $\vartheta_F$ is a section of
$\LL_L^{\,m}$ nonzero at $[E]$. This proves (i).
For $[E]\in\ud$, apply Proposition~\ref{th:aux} (ii) with
$\Delta=(\det F_0)^m$. Then $\vartheta_F$ is a section of
$\OO(m\Theta_{F_0})$ nonzero at $[E]$, proving (ii).
\end{proof}

\bibliographystyle{amsplain}
\bibliography{theta_linear}

@article{DN89,
 author = {Dr{\'e}zet, Jean-Marc and Narasimhan, M. S.},
 title = {Groupe de {Picard} des vari{\'e}t{\'e}s de modules de fibr{\'e}s semi-stables sur les courbes alg{\'e}briques},
 journal = {Invent. Math.}, volume = {97}, number = {1}, year = {1989}, pages = {53--94}
}

@article{KM76,
 author = {Knudsen, Finn F. and Mumford, David},
 title = {The projectivity of the moduli space of stable curves. {I}. {Preliminaries} on ``det'' and ``{Div}''},
 journal = {Math. Scand.}, volume = {39}, number = {1}, year = {1976}, pages = {19--55}
}

@article{Ray82,
 author = {Raynaud, Michel}, title = {Sections des fibr{\'e}s vectoriels sur une courbe},
 journal = {Bull. Soc. Math. France}, volume = {110}, year = {1982}, pages = {103--125}
}

@article{Fal93,
 author = {Faltings, Gerd}, title = {Stable {$G$}-bundles and projective connections},
 journal = {J. Algebraic Geom.}, volume = {2}, number = {3}, year = {1993}, pages = {507--568}
}

@incollection{LP96,
 author = {Le Potier, Joseph}, title = {Module des fibr{\'e}s semi-stables et fonctions th{\^e}ta},
 booktitle = {Moduli of vector bundles ({Sanda}, 1994; {Kyoto}, 1994)},
 editor = {Maruyama, Masaki}, series = {Lecture Notes in Pure and Appl. Math.},
 volume = {179}, publisher = {Dekker}, address = {New York}, year = {1996}, pages = {83--101}
}

@article{Hein97,
 author = {Hein, Georg}, title = {On the generalized theta divisor},
 journal = {Beitr{\"a}ge Algebra Geom.}, volume = {38}, number = {1}, year = {1997}, pages = {95--98}
}

@article{Pop01,
 author = {Popa, Mihnea},
 title = {Dimension estimates for {Hilbert} schemes and effective base point freeness on moduli spaces of vector bundles on curves},
 journal = {Duke Math. J.}, volume = {107}, number = {3}, year = {2001}, pages = {469--495}
}

@article{Pop02,
 author = {Popa, Mihnea}, title = {Verlinde bundles and generalized theta linear series},
 journal = {Trans. Amer. Math. Soc.}, volume = {354}, number = {5}, year = {2002}, pages = {1869--1898}
}

@article{PR03,
 author = {Popa, Mihnea and Roth, Mike}, title = {Stable maps and {Quot} schemes},
 journal = {Invent. Math.}, volume = {152}, number = {3}, year = {2003}, pages = {625--663}
}

@article{EP04,
 author = {Esteves, Eduardo and Popa, Mihnea}, title = {Effective very ampleness for generalized theta divisors},
 journal = {Duke Math. J.}, volume = {123}, number = {3}, year = {2004}, pages = {429--444}
}

@article{DM17,
 author = {Derksen, Harm and Makam, Visu},
 title = {Polynomial degree bounds for matrix semi-invariants},
 journal = {Adv. Math.}, volume = {310}, year = {2017}, pages = {44--63},
 eprint = {1512.03393}, archivePrefix = {arXiv}, url = {https://arxiv.org/abs/1512.03393}
}

@article{HP14,
 author = {Hein, Georg and Ploog, David}, title = {Postnikov-stability versus semistability of sheaves},
 journal = {Asian J. Math.}, volume = {18}, number = {2}, year = {2014}, pages = {247--262},
 doi = {10.4310/AJM.2014.v18.n2.a4}, eprint = {0901.1554}, archivePrefix = {arXiv}
}

@incollection{Pop13,
 author = {Popa, Mihnea},
 title = {Generalized theta linear series on moduli spaces of vector bundles on curves},
 booktitle = {Handbook of moduli. {Vol. III}}, editor = {Farkas, Gavril and Morrison, Ian},
 series = {Adv. Lect. Math. (ALM)}, volume = {26}, publisher = {International Press},
 address = {Somerville, MA}, year = {2013}, pages = {219--255},
 eprint = {0712.3192}, archivePrefix = {arXiv}, url = {https://arxiv.org/abs/0712.3192}
}

@incollection{ABB22,
 author = {Alper, Jarod and Belmans, Pieter and Bragg, Daniel and Liang, Jason and Tajakka, Tuomas},
 title = {Projectivity of the moduli space of vector bundles on a curve},
 editor = {Belmans, Pieter and Ho, Wei and de Jong, Aise Johan},
 booktitle = {Stacks Project Expository Collection}, series = {London Math. Soc. Lecture Note Ser.},
 volume = {480}, publisher = {Cambridge University Press}, address = {Cambridge},
 year = {2022}, pages = {90--125}, eprint = {2206.06195}, archivePrefix = {arXiv},
 doi = {10.1017/9781009051897.005}
}

@article{Hof,
 author = {Hoffmann, Norbert},
 title = {Rationality and {Poincar\'e} families for vector bundles with extra structure on a curve},
 journal = {Int. Math. Res. Not. IMRN}, year = {2007}, pages = {Art. ID rnm010, 30 pp.},
 doi = {10.1093/imrn/rnm010}, eprint = {math/0511656}, archivePrefix = {arXiv}
}

@article{DL,
 author = {Dhillon, Ajneet and Lemire, Nicole},
 title = {Upper bounds for the essential dimension of the moduli stack of {$\mathrm{SL}_n$}-bundles over a curve},
 journal = {Transform. Groups}, volume = {14}, number = {4}, pages = {747--770}, year = {2009},
 doi = {10.1007/s00031-009-9069-6}, eprint = {0908.0309}, archivePrefix = {arXiv}
}

@article{BDH,
 author = {Biswas, Indranil and Dhillon, Ajneet and Hoffmann, Norbert},
 title = {On the essential dimension of coherent sheaves}, journal = {J. Reine Angew. Math.},
 volume = {735}, pages = {265--285}, year = {2018}, doi = {10.1515/crelle-2015-0028},
 eprint = {1306.6432}, archivePrefix = {arXiv}
}

@misc{Iwa,
 author = {Iwamasa, Yuni},
 title = {Blow-up size for the noncommutative rank of linear symbolic matrices with low-rank coefficients},
 howpublished = {Preprint, \href{https://arxiv.org/abs/2611.31963v2}{arXiv:2611.31963v2}},
 year = {2026}
}

@book{Fulton,
 author={Fulton, William}, title={Intersection theory}, series={Ergebnisse der Mathematik und ihrer Grenzgebiete (3)},
 volume={2}, edition={Second}, publisher={Springer-Verlag}, address={Berlin}, year={1998}
}

@misc{stacks,
 author={{The Stacks Project Authors}}, title={The {Stacks Project}},
 howpublished={\url{https://stacks.math.columbia.edu}}, year={2026}
}

@article{Pop99,
 author = {Popa, Mihnea}, title = {On the base locus of the generalized theta divisor},
 journal = {C. R. Acad. Sci. Paris S{\'e}r. I Math.}, volume = {329}, number = {6},
 year = {1999}, pages = {507--512}
}

@article{BDFHMT26,
 author = {Belmans, Pieter and Damiolini, Chiara and Franzen, Hans and Hoskins, Victoria and Makarova, Svetlana and Tajakka, Tuomas},
 title = {Projectivity and effective global generation of determinantal line bundles on quiver moduli},
 journal = {Algebra Number Theory}, volume = {20}, number = {4}, year = {2026}, pages = {747--800},
 doi = {10.2140/ant.2026.20.747}, eprint = {2210.00033}, archivePrefix = {arXiv}
}

@misc{DHMT24,
 author = {Damiolini, Chiara and Hoskins, Victoria and Makarova, Svetlana and Taams, Lisanne},
 title = {Projectivity of good moduli spaces of vector bundles on stacky curves},
 year = {2024}, howpublished = {arXiv:2407.04412}, url = {https://arxiv.org/abs/2407.04412}
}

@article{BH,
 author={Biswas, Indranil and Hein, Georg},
 title={Generalization of a criterion for semistable vector bundles},
 journal={Finite Fields Appl.}, volume={15}, year={2009}, number={5}, pages={580--584}
}

@article{CGT,
 author={Casalaina-Martin, Sebastian and Gwena, Tawanda and Teixidor i Bigas, Montserrat},
 title={Some examples of vector bundles in the base locus of the generalized theta divisor},
 journal={C. R. Math. Acad. Sci. Paris}, volume={347}, year={2009}, number={3-4},
 pages={173--176}, doi={10.1016/j.crma.2008.12.014}
}

@incollection{Hof10,
 author = {Hoffmann, Norbert},
 title = {Moduli stacks of vector bundles on curves and the {King--Schofield} rationality proof},
 editor = {Bogomolov, Fedor and Tschinkel, Yuri},
 booktitle = {Cohomological and Geometric Approaches to Rationality Problems},
 series = {Progr. Math.}, volume = {282}, publisher = {Birkh\"auser},
 address = {Boston}, year = {2010}, pages = {133--148},
 doi = {10.1007/978-0-8176-4934-0_5}, eprint = {math/0511660}, archivePrefix = {arXiv}
}

@article{HHN21,
 author = {Hitching, George H. and Hoff, Michael and Newstead, Peter E.},
 title = {Nonemptiness and smoothness of twisted {Brill--Noether} loci},
 journal = {Ann. Mat. Pura Appl. (4)}, volume = {200}, year = {2021},
 pages = {685--709}, doi = {10.1007/s10231-020-01009-x}
}

@incollection{LN03,
 author = {Lange, Herbert and Newstead, Peter E.},
 title = {Maximal subbundles and {Gromov--Witten} invariants},
 booktitle = {A Tribute to {C. S. Seshadri}},
 publisher = {Hindustan Book Agency}, address = {New Delhi},
 year = {2003}, pages = {310--322}, doi = {10.1007/978-93-86279-11-8_20},
 eprint = {math/0204216}, archivePrefix = {arXiv}
}

@article{Hol04,
 author = {Holla, Yogish I.},
 title = {Counting maximal subbundles via {Gromov--Witten} invariants},
 journal = {Math. Ann.}, volume = {328}, number = {1-2}, year = {2004},
 pages = {121--133}, doi = {10.1007/s00208-003-0475-0},
 eprint = {math/0205069}, archivePrefix = {arXiv}
}

@misc{Gillam,
 author = {Gillam, W. D.},
 title = {Maximal subbundles, {Quot} schemes, and curve counting},
 year = {2011}, howpublished = {Preprint, \href{https://arxiv.org/abs/1103.2169}{arXiv:1103.2169}}
}

@article{Oxb00,
 author = {Oxbury, W. M.},
 title = {Varieties of maximal line subbundles},
 journal = {Math. Proc. Cambridge Philos. Soc.},
 volume = {129}, number = {1}, year = {2000}, pages = {9--18},
 doi = {10.1017/S0305004199004302}
}

@article{OT02,
 author = {Okonek, Christian and Teleman, Andrei},
 title = {Gauge theoretical equivariant {Gromov--Witten} invariants and the full {Seiberg--Witten} invariants of ruled surfaces},
 journal = {Comm. Math. Phys.}, volume = {227}, number = {3},
 year = {2002}, pages = {551--585}, doi = {10.1007/s002200200637},
 eprint = {math/0102119}, archivePrefix = {arXiv}
}

@article{Hof12,
 author = {Hoffmann, Norbert},
 title = {The {Picard} group of a coarse moduli space of vector bundles in positive characteristic},
 journal = {Cent. Eur. J. Math.}, volume = {10}, number = {4},
 year = {2012}, pages = {1306--1313}, doi = {10.2478/s11533-012-0064-0},
 eprint = {1204.4418}, archivePrefix = {arXiv}
}

@incollection{MilJac,
 author = {Milne, J. S.}, title = {Jacobian varieties},
 editor = {Cornell, Gary and Silverman, Joseph H.},
 booktitle = {Arithmetic geometry ({Storrs}, {Conn.}, 1984)},
 publisher = {Springer-Verlag}, address = {New York},
 year = {1986}, pages = {167--212},
 doi = {10.1007/978-1-4613-8655-1_7},
 url = {https://www.jmilne.org/math/articles/1986c.pdf}
}

@book{HL10,
 author = {Huybrechts, Daniel and Lehn, Manfred},
 title = {The geometry of moduli spaces of sheaves},
 edition = {Second}, series = {Cambridge Mathematical Library},
 publisher = {Cambridge University Press}, address = {Cambridge},
 year = {2010}, doi = {10.1017/CBO9780511711985}
}
\end{document}